\documentclass[a4paper,12pt]{article}
\usepackage{amsmath,amssymb,amsthm}
\usepackage[margin=27mm]{geometry}
\usepackage[hidelinks]{hyperref}
\allowdisplaybreaks[2]
\newtheorem{theorem}{Theorem}[section]
\newtheorem{lemma}[theorem]{Lemma}
\newtheorem{corollary}[theorem]{Corollary}
\newtheorem{proposition}[theorem]{Proposition}
\theoremstyle{definition}
\newtheorem{example}[theorem]{Example}
\numberwithin{equation}{section}
\newcommand{\C}{\mathbb C}
\newcommand{\N}{\mathbb N}
\DeclareMathOperator{\ran}{ran}
\DeclareMathOperator{\diag}{diag}
\title{Irreducibility of Tensor Sums and Applications to Unilateral Weighted Shifts}
\author{Xudi Wang\thanks{Corresponding author. Email: \texttt{wangxd512@xaut.edu.cn}}}
\date{}
\begin{document}
\maketitle
\begin{abstract}
Let $A$ and $B$ be irreducible bounded operators on nonzero complex Hilbert spaces $H$ and $K$, respectively. We prove that the tensor sum $T=A\otimes I_K+I_H\otimes B$ is irreducible if and only if the von Neumann algebra generated by $T$ contains $[A^*,A]\otimes I_K$. We apply this criterion to bounded unilateral weighted shifts with strictly positive weights. For two forward shifts or two backward shifts, the tensor sum is reducible precisely when the shifts are unitarily equivalent. In that case its only nontrivial reducing subspaces are the symmetric and antisymmetric subspaces after a unitary identification of the factors. The tensor sum of a forward shift and a backward shift is always irreducible. The key step is to show that the differences of adjacent diagonal entries of a sequence of iterated commutators distinguish all positions in each shift. These results settle Guo and Wang's conjecture on $M_{z+w}$ and establish the irreducibility of $T_{z+\bar w}$ on weighted Hardy spaces.
\end{abstract}

\par

\section{Introduction}\label{sec:introduction}
Let $H,K$ be nonzero complex Hilbert spaces, and let $A\in\mathcal B(H)$, $B\in\mathcal B(K)$. On the Hilbert space tensor product $H\otimes K$, the operator
\begin{equation}\label{sum}
 T=A\otimes I_K+I_H\otimes B
\end{equation}
is called the tensor sum of $A$ and $B$ \cite{kl2011}. In finite dimensions, this operation is also known as the Kronecker sum \cite[Section~4.4]{hj1991}, \cite[Section~B.13]{higham2008}. Its connection with the classical Sylvester equation \cite{br1997}
\[
 AX-XB=Y
\]
can be seen by fixing orthonormal bases $(e_i)$ of $H$ and $(f_j)$ of $K$ and identifying $e_i\otimes f_j$ with the rectangular matrix unit $E_{ij}$. Under this identification, $T$ acts by $X\mapsto AX+XB^{\mathsf T}$. Thus the Sylvester operator $X\mapsto AX-XB$ corresponds to the tensor sum of $A$ and $-B^{\mathsf T}$.

We are concerned with reducing subspaces of tensor sums. For a bounded operator $T$, let $W^*(T)$ denote the unital von Neumann algebra generated by $T$, and let $V^*(T)=W^*(T)'=\{T,T^*\}'$. A closed subspace that is invariant under both $T$ and $T^*$ is called a reducing subspace of $T$. The corresponding orthogonal projections are precisely the projections in $V^*(T)$. By the spectral theorem, $T$ is irreducible if and only if $V^*(T)=\C I$. If $P$ is a nontrivial reducing projection of $A$, then $P\otimes I_K$ is a nontrivial reducing projection of $T$. The same holds for $B$. More generally,
\[
 V^*(A)\,\overline\otimes\,V^*(B)\subseteq V^*(T),
\]
where $\overline\otimes$ denotes the spatial tensor product of von Neumann algebras. When $A$ and $B$ are both irreducible, the left-hand side contains only scalar operators. For such factors, asking when equality holds leads to the following question of Guo and Wang \cite[Section~4.3, Question~3]{gw2018}.

\begin{quote}
\bfseries If $A$ and $B$ are irreducible, under what conditions is their tensor sum $A\otimes I_K+I_H\otimes B$ irreducible?
\end{quote}

Suppose that $A$ and $B$ are unitarily equivalent and that both spaces have dimension at least two. After identifying the two factors by a unitary intertwiner, we have $A=B$. The flip $F(x\otimes y)=y\otimes x$ then commutes with $T$ and $T^*$, so its symmetric and antisymmetric eigenspaces reduce $T$. Does unitary inequivalence of the irreducible factors suffice to make their tensor sum irreducible?

The answer is negative in general \cite[Proposition~4.6 and Remark~4.7]{gw2018}. Adding a scalar multiple of the identity to one factor merely translates the tensor sum by a scalar and hence preserves its reducing subspaces, even though the factors may cease to be unitarily equivalent. The example involving $-A^{\mathsf T}$ in Section~\ref{general} shows that excluding such translations is still insufficient.

We therefore turn to a more direct question. Given the tensor sum $T$, can we recover $A\otimes I_K$ and $I_H\otimes B$ separately from $T$ and $T^*$? If one of them can be recovered in $W^*(T)$, the other follows by subtraction. When both factors are irreducible, this guarantees $W^*(T)=\mathcal B(H\otimes K)$. The difficulty lies in separating the actions of the two factors.

To this end, we consider the self-commutator of $T$. With the convention $[X,Y]=XY-YX$, we have
\[
 [T^*,T]=[A^*,A]\otimes I_K+I_H\otimes[B^*,B].
\]
The right-hand side is again a tensor sum, but its two summands are self-adjoint. We first prove that as soon as either of these two summands can be isolated in $W^*(T)$, both factors can be recovered, which yields the irreducibility of $T$ (Theorem~\ref{crit}). This criterion imposes no restrictions on the dimension or separability of the Hilbert spaces.

In what situations can one see from the structure of the factors whether such separation is possible? Unilateral weighted shifts provide a natural example. If $Ae_n=a_ne_{n+1}$ with $a_n>0$, then
\[
 [A^*,A]e_n=(a_n^2-a_{n-1}^2)e_n,\qquad a_{-1}=0.
\]
The self-commutator turns the squares of the weights into first-order differences. A general operator-algebraic problem is thus linked to differences of sequences on the half-line.

Another motivation for studying unilateral weighted shifts comes from reducing subspaces of multivariable multiplication operators. Dan and Huang \cite{dh} studied the multiplication operator with symbol $z^k+w^l$ on the Bergman space of the bidisk. Wang, Dan and Huang \cite{wdh} gave a complete characterization of reducing subspaces for the symbol $\alpha z^k+\beta w^l$. For each pair of residue classes modulo $k$ and $l$, the monomials whose exponents belong to these classes span a reducing subspace after closure. On each such subspace, multiplication by $z^k$ and by $w^l$ acts by weighted shifts in the two coordinate directions. This decomposition leads naturally to tensor sums of unilateral weighted shifts.

Let $A$ and $B$ be bounded forward unilateral weighted shifts with strictly positive weights, and write
\[
 T_+=A\otimes I+I\otimes B,\qquad T_-=A\otimes I+I\otimes B^*.
\]
These two operators correspond to $M_{z+w}$ and $T_{z+\bar w}=M_z+M_w^*$ on weighted Hardy spaces, respectively. On the Hardy space of the bidisk, the former is reducible because of symmetry under interchange of the variables, while the latter is irreducible \cite[Section~4.4]{gw2018}. When the two variables carry different weights, interchange of the variables need not give a unitary operator. In this case, can $M_{z+w}$ still have nontrivial reducing subspaces? Can changing the weights make $T_{z+\bar w}$ reducible?

Guo and Wang \cite[Theorem~1.1]{gw2016} proved that if both shifts are simple, then $T_+$ is reducible if and only if $A$ and $B$ are unitarily equivalent. Simplicity requires every third difference of the squared weights to be nonzero. This excludes even constant weights. In their subsequent study of graded structures, Guo and Wang \cite[Section~4.3, Conjecture~4.8]{gw2018} conjectured that on $H^2(\omega,\delta)$, reducibility of $M_{z+w}$ implies $\omega\sim\delta$, meaning that the two sequences of shift weights agree term by term. This conjecture specializes Question~3 of that paper to forward unilateral weighted shifts.

Gu \cite{gu} studied non-analytic Toeplitz operators on several spaces of holomorphic functions on the bidisk, including the Hardy and Dirichlet spaces. Using the kernel method for $\mathcal S_T$-graded modules, Wang, Gao and Min \cite[Propositions~5.2 and~5.5]{wgm2026} showed that $T_+$ is irreducible if and only if the grading by total degree is stable. They also proved that the grading of $T_-$ by the difference of the degrees is \emph{double stable}, in their terminology. The irreducibility of this type~II standard model remained open in general.

The earlier work on simple shifts used finite differences of the squared weights. The subsequent approach via graded modules focused on stability. Here we return to differences, but use an entire sequence of iterated commutators. To see why a finite number of iterations may be insufficient, consider a shift with constant weights. Its self-commutator is supported at the initial basis vector, and each successive double commutator extends the support by at most one position. We prove that the full sequence of differences between adjacent diagonal entries distinguishes any two positions within a single shift. No nondegeneracy condition on finite differences is needed.

Fourier averaging then shows that reducibility forces a one-to-one correspondence between the edges of the two shifts. This correspondence preserves both weights and adjacency. Since the half-line has a unique endpoint, it must match each edge with the edge of the same index. Consequently, reducibility forces the weights to agree term by term for both $T_+$ and $T_-$. The distinction between the two operators emerges when the weights agree. For $T_+$, the flip generates the entire joint commutant of $T_+$ and $T_+^*$. For $T_-$, we construct a rank-one projection in $W^*(T_-)$ whose range is spanned by a cyclic vector for this algebra. This proves Theorem~\ref{main} and resolves both questions about the weighted Hardy space models.

\section{An irreducibility criterion and examples}\label{general}
\subsection{The self-commutator criterion}
With the notation of \eqref{sum}, the identity
\begin{equation}\label{comm}
 [T^*,T]=[A^*,A]\otimes I_K+I_H\otimes[B^*,B]
\end{equation}
shows that the sum on the right belongs to $W^*(T)$. The key question is whether either summand belongs to this algebra individually.

\begin{theorem}\label{crit}
Let $A\in\mathcal B(H)$ and $B\in\mathcal B(K)$ be irreducible, and set $T=A\otimes I_K+I_H\otimes B$. The following conditions are equivalent.
\begin{enumerate}
\item $T$ is irreducible.
\item $[A^*,A]\otimes I_K\in W^*(T)$.
\item $I_H\otimes[B^*,B]\in W^*(T)$.
\end{enumerate}
\end{theorem}
\begin{proof}
If $T$ is irreducible, then $W^*(T)'=\C I$. The bicommutant theorem gives $W^*(T)=\mathcal B(H\otimes K)$, proving (2) and (3).

By \eqref{comm}, the last two conditions are equivalent. Conversely, suppose that $[A^*,A]\otimes I_K\in W^*(T)$, and set
\[
 \mathcal M=\{X\in\mathcal{B}(H):X\otimes I_K\in W^*(T)\}.
\]
The map $X\mapsto X\otimes I_K$ is a normal unital $*$-embedding, so $\mathcal M$ is a von Neumann algebra in $\mathcal{B}(H)$ and $[A^*,A]\in\mathcal M$. For any $X\in\mathcal M$,
\[
 [T,X\otimes I_K]=[A,X]\otimes I_K\in W^*(T).
\]
Therefore $X\mapsto[A,X]$ is a bounded derivation on $\mathcal M$. By Sakai's theorem on inner derivations \cite{sakai}, there exists $A_0\in\mathcal M$ such that $[A,X]=[A_0,X]$ for all $X\in\mathcal M$. Put $A_1=A-A_0$. Then $A_1\in\mathcal M'$.

Since $A_0,A_0^*\in\mathcal M$ while $A_1,A_1^*\in\mathcal M'$, every central element of $\mathcal M$ commutes with $A$ and $A^*$. By the irreducibility of $A$,
\[
 \mathcal M\cap\mathcal M'=\mathbb C I_H.
\]
On the other hand, when expanding the self-commutator of $A=A_0+A_1$, the cross terms vanish by commutativity, so
\[
 [A_1^*,A_1]=[A^*,A]-[A_0^*,A_0]\in\mathcal M.
\]
The left-hand side also belongs to $\mathcal M'$. Hence $[A_1^*,A_1]\in\mathbb C I_H$. By the Wintner--Wielandt theorem (see \cite[p.~369]{tao2019}), the identity operator cannot be expressed as a commutator of two bounded operators, so $[A_1^*,A_1]=0$, that is, $A_1$ is normal.

In this case $A_1$ commutes with $A_0,A_0^*,A_1^*$, and hence with $A,A^*$. Using the irreducibility of $A$ again gives $A_1\in\mathbb C I_H$, and thus $A\in\mathcal M$. Therefore $A\otimes I_K\in W^*(T)$, and subtraction gives $I_H\otimes B\in W^*(T)$. Since $A$ and $B$ are irreducible, $W^*(T)$ contains both $\mathcal{B}(H)\otimes I_K$ and $I_H\otimes\mathcal{B}(K)$. These two algebras together generate $\mathcal{B}(H\otimes K)$, so $T$ is irreducible.
\end{proof}

\subsection{A spectral condition and two examples of reducibility}
If each sum of spectral values of the real parts has a unique representation, continuous functional calculus separates the real parts. One further commutator then gives the desired self-commutator. Throughout this subsection, both factors are irreducible.
\begin{proposition}
Suppose $A$ and $B$ are irreducible. Set $X=\operatorname{Re}A$ and $U=\operatorname{Re}B$. If the addition map
\[
 \sigma(X)\times\sigma(U)\longrightarrow\mathbb R,\quad (x,u)\longmapsto x+u
\]
is injective, then $T$ is irreducible.
\end{proposition}

\begin{proof}
Since the above map is a continuous injection from a compact space into a Hausdorff space, it has a continuous inverse on its image. Hence there exists a continuous function $f$ such that
\[
 f(x+u)=x,\quad x\in\sigma(X),\quad u\in\sigma(U).
\]
By the joint continuous functional calculus,
\[
 X\otimes I=f(\operatorname{Re}T)\in W^*(T).
\]
Consequently,
\[
 [A^*,A]\otimes I=2i[X\otimes I,\operatorname{Im}T]
 \in W^*(T).
\]
By Theorem~\ref{crit}, $T$ is irreducible.
\end{proof}

The following example shows that even when $A$ and $B$ are both irreducible, their tensor sum $A\otimes I+I\otimes B$ can still be reducible.

\begin{example}[Unitary conjugation and scalar translation]
Let $A\in\mathcal B(H)$ be irreducible, and let $\dim H\ge2$.
Take a unitary operator $U\colon H\to K$ and any $\lambda\in\mathbb C$, and set
\[
 B=UAU^*+\lambda I_K.
\]
Then $B$ is irreducible while $T$ is reducible.
\end{example}

\begin{proof}
By the definition of $B$, $B$ is also irreducible.
Using the unitary operator $I_H\otimes U^*$, we obtain
\[
 (I_H\otimes U^*)T(I_H\otimes U)
 =A\otimes I_H+I_H\otimes A+\lambda I.
\]
Let $F$ be the flip operator, namely
\[
 F(x\otimes y)=y\otimes x.
\]
Then $F$ commutes with the above operator and its adjoint.
Since $\dim H\ge2$, both the symmetric and antisymmetric subspaces of $F$ are nonzero, so
\[
 P=\frac{I-F}{2}
\]
is a nontrivial reducing projection of the operator after unitary conjugation.
Therefore $T$ is reducible.
\end{proof}

For example, one may take
\[
 A=B=
 \begin{pmatrix}
 0&1\\
 0&0
 \end{pmatrix}.
\]
Here $A$ is irreducible because $A$ and $A^*$ generate all $2\times2$ matrix units. Denote this matrix by $J$. Taking $A=I+J$ and $B=J$ gives the example in \cite[Remark~4.7]{gw2018}. Their spectra are $\{1\}$ and $\{0\}$, respectively, so they are not unitarily equivalent, yet the tensor sum still has the one-dimensional reducing subspace $\C(e_1\otimes e_2-e_2\otimes e_1)$.

If scalar translations after unitary conjugation are also excluded, must the tensor sum be irreducible? The following example shows that in the finite-dimensional case there is another way to produce a one-dimensional reducing subspace.

\begin{example}[A negative transpose produces a common null vector]
Let $A\in\mathcal B(\mathbb C^d)$ be an irreducible matrix with $d\ge2$. Relative to a fixed orthonormal basis, set
\[
 B=-A^{\mathsf T}.
\]
Then $B$ is irreducible while $T$ is reducible.
\end{example}

\begin{proof}
Since
\[
 (A^{\mathsf T})^*=(A^*)^{\mathsf T},
\]
each $X\in\{B,B^*\}'$ satisfies $X^{\mathsf T}\in\{A,A^*\}'=\C I$. Thus $B$ is irreducible.

Let
\[
 \Omega=\sum_{j=1}^d e_j\otimes e_j.
\]
For any $X\in\mathcal B(\mathbb C^d)$, we have
\[
 (X\otimes I)\Omega
 =(I\otimes X^{\mathsf T})\Omega.
\]
Taking $X=A$ and $X=A^*$, respectively, we obtain
\[
 \begin{aligned}
 T\Omega
 &=(A\otimes I-I\otimes A^{\mathsf T})\Omega=0,\\
 T^*\Omega
 &=(A^*\otimes I-I\otimes(A^*)^{\mathsf T})\Omega=0.
 \end{aligned}
\]
Thus $\C\Omega\subseteq\ker T\cap\ker T^*$. In particular, $\C\Omega$ is a nonzero proper reducing subspace of $T$.

To see that the factors need not be unitarily equivalent even up to a scalar translation, take
\[
 A=
 \begin{pmatrix}
 0&0&0\\
 0&1&0\\
 0&0&3
 \end{pmatrix}
 +i
 \begin{pmatrix}
 0&1&0\\
 1&0&1\\
 0&1&0
 \end{pmatrix}.
\]
If an orthogonal projection commutes with both $A$ and $A^*$, then it commutes with $\operatorname{Re}A$. Since the three diagonal entries of $\operatorname{Re}A$ are distinct, this projection is diagonal. It also commutes with $\operatorname{Im}A$, so its three diagonal entries are equal. Hence $A$ is irreducible. Moreover,
\[
 \sigma(\operatorname{Re}A)=\{0,1,3\},
 \qquad
 \sigma(\operatorname{Re}B)=\{-3,-1,0\}.
\]
The successive differences of the ordered spectra of the two real parts are $1,2$ and $2,1$, respectively. A real translation preserves these gaps, so there do not exist a unitary operator $U$ and a scalar $\lambda$ such that
\[
 B=UAU^*+\lambda I.
\]
\end{proof}

\section{Tensor sums of unilateral weighted shifts}\label{shifts}
The examples in Section~\ref{general} show that unitary inequivalence alone does not guarantee irreducibility of a tensor sum. For unilateral weighted shifts, the weight sequence determines both the unitary equivalence class of the shift and the diagonal entries of the self-commutator. We will prove that in this class of operators, unitary equivalence precisely characterizes the reducibility of the tensor sum.

\subsection{Main result}
Let $H=\ell^2(\N_0)$, where $\N_0=\{0,1,\ldots\}$, and denote the standard orthonormal basis of $H$ by $(e_n)_{n\ge0}$. Given bounded sequences $a=(a_n)$ and $b=(b_n)$ of strictly positive real numbers, set
\[
 Ae_n=a_ne_{n+1},\qquad Be_n=b_ne_{n+1}\quad(n\ge0).
\]
On $H\otimes H$ consider the tensor sums
\[
 T_+=A\otimes I+I\otimes B,\qquad
 T_-=A\otimes I+I\otimes B^*.
\]
The subscripts indicate whether the two shifts have the same or opposite directions. The normalized monomial basis identifies the two weighted Hardy space models with $T_+$ and $T_-$. Conversely, every bounded sequence of strictly positive weights arises as the sequence of ratios of consecutive monomial norms (Section~\ref{sec:app}).

The main result of this paper is the following.

\begin{theorem}\label{main}
Let $A$ and $B$ be bounded forward unilateral weighted shifts with strictly positive weight sequences $a$ and $b$, respectively. Let $F(x\otimes y)=y\otimes x$. Then
\[
 V^*(T_+)=
 \begin{cases}
 \C I,&a\ne b,\\
 \C I+\C F,&a=b,
 \end{cases}
 \qquad V^*(T_-)=\C I.
\]
When $a=b$, $T_+$ has exactly two nontrivial reducing subspaces, $\ker(F-I)$ and $\ker(F+I)$, and both are minimal reducing subspaces.
\end{theorem}

Here $a=b$ means termwise equality, which is equivalent to $A$ and $B$ being unitarily equivalent. Indeed, if a unitary operator $U$ satisfies $UA=BU$, then $U$ maps $\ker A^*$ onto $\ker B^*$, so $Ue_0=\lambda e_0$ with $|\lambda|=1$. For every $n\ge1$, comparing the norms of $A^ne_0$ and $B^ne_0$ gives $a_0\cdots a_{n-1}=b_0\cdots b_{n-1}$. Taking successive ratios yields $a=b$. Passing to adjoints or interchanging the tensor factors does not change irreducibility, so the theorem also covers two backward shifts and the case where the backward shift comes first. For nonzero complex weights, choosing the phases of the basis vectors successively reduces the weights to their moduli. In that case the flip operator should be understood in the transformed basis.

For $T_+$, the main task is to deduce equality of the weights from reducibility. In the opposite-direction case, $A$ has trivial kernel while $\ker B^*=\C e_0$, so the two are never unitarily equivalent. Even when $a=b$, it remains to prove that there is no nontrivial reducing subspace in this case.

\subsection{A matrix unit in one tensor factor}
For the next lemma, only the first factor needs to be a unilateral weighted shift. Let $E_{ij}$ denote the matrix unit on $H=\ell^2(\N_0)$ defined by $E_{ij}e_k=\delta_{jk}e_i$, and set $P_i=E_{ii}$. Every forward shift $A$ with strictly positive weights is irreducible. Indeed, an operator commuting with both $A$ and $A^*$ acts as a scalar on $\ker A^*=\C e_0$, hence as the same scalar on each $A^ne_0$. Since the weights are nonzero, these vectors span a dense subspace.

\begin{lemma}\label{unit}
Let $H=\ell^2(\mathbb N_0)$, let $K$ be a nonzero complex Hilbert space, let $A\in\mathcal B(H)$ be a forward unilateral weighted shift with strictly positive weights, and let $B\in\mathcal B(K)$ be any irreducible operator. Set
\[
 T=A\otimes I+I\otimes B.
\]
Then the following conditions are equivalent.
\begin{enumerate}
\item $T$ is irreducible.
\item there exists $i\geq0$ such that $P_i\otimes I\in W^*(T)$.
\item there exist $i,j\geq0$ such that $E_{ij}\otimes I\in W^*(T)$.
\end{enumerate}
\end{lemma}

\begin{proof}
By the double commutant theorem and $E_{ij}E_{ij}^*=P_i$, we have $(1)\Rightarrow(3)\Rightarrow(2)$.

It remains to prove $(2)\Rightarrow(1)$.

Write $Q_n=P_n\otimes I$, and let $a=(a_n)_{n\geq0}$ be the weights of $A$. If $Q_n\in W^*(T)$, then
\[
 (I-Q_n)TQ_n
 =a_nE_{n+1,n}\otimes I,
\]
and, for $n\geq1$,
\[
 Q_nT(I-Q_n)
 =a_{n-1}E_{n,n-1}\otimes I.
\]
Taking adjoints and products gives neighboring coordinate projections. By induction,
\[
 P_n\otimes I\in W^*(T),\qquad n\geq0.
\]
With the convention $a_{-1}=0$, we then have
\[
 [A^*,A]\otimes I
 =\sum_{n\geq0}(a_n^2-a_{n-1}^2)P_n\otimes I
 \in W^*(T),
\]
where the series converges in the strong operator topology.

By Theorem~\ref{crit}, $T$ is irreducible.
\end{proof}

Taking adjoints and interchanging the factors shows that Lemma~\ref{unit} also holds for backward shifts and for the case where the shift is in the second factor.

\section{Separation by differences on the half-line}\label{sec:diff}
Let $w=(w_n)_{n\ge0}$ be a bounded sequence of strictly positive numbers and put $w_{-1}=0$. Define a bounded linear operator $L$ on the space $\ell^\infty(\mathbb N_0)$ of bounded sequences by
\[
 (Lh)_n=w_n(h_n-h_{n+1})+w_{n-1}(h_n-h_{n-1}),\quad h\in\ell^\infty(\mathbb N_0),
\]
where the second term vanishes for $n=0$.

Write $d_n=w_n-w_{n-1}$. The operator $L$ arises naturally from the double commutator below.

\begin{lemma}[Double commutators for a weighted shift]
Let $A$ be a bounded forward shift with strictly positive weights, $Ae_n=a_ne_{n+1}$, and let $D=\operatorname{diag}(h)$, where $h\in\ell^\infty$. Construct $L$ using $w_n=a_n^2$. Then
\[
 [A^*,[A,D]]=[A,[A^*,D]]=\operatorname{diag}(Lh).
\]
\end{lemma}

\begin{proof}
A direct computation gives
\[
 [A,D]e_n=a_n(h_n-h_{n+1})e_{n+1},
\]
hence
\[
 [A^*,[A,D]]e_n=(Lh)_ne_n.
\]
On the other hand, since $[A^*,A]$ and $D$ are both diagonal operators, the Jacobi identity gives
\[
 [A^*,[A,D]]-[A,[A^*,D]]=[[A^*,A],D]=0.
\]
\end{proof}

Next, we use the endpoint of the half-line to determine the generalized null space of $L$.

\begin{lemma}\label{kerL}
If $h\in\ell^\infty(\mathbb N_0)$ and $Lh$ is a constant sequence, then $Lh=0$ and $h$ is also a constant sequence. More generally, if $L^rh=0$ for some $r\ge1$, then $h$ is constant.
\end{lemma}

\begin{proof}
For any bounded sequence $h$, telescoping gives
\[
 \sum_{j=0}^{n}(Lh)_j=w_n(h_n-h_{n+1}),
 \qquad
 \sum_{j=0}^{n}d_j=w_n.                                      \tag{$\ast$}
\]
If $Lh$ is the constant vector $(c,c,\ldots)$, then the right-hand side of $(n+1)c=w_n(h_n-h_{n+1})$ is bounded, so $c=0$. Since $w_n>0$, it follows that $h$ is a constant vector. Repeated application of this fact shows that, among bounded sequences, $L^rh=0$ for $r\ge1$ implies that $h$ is constant.
\end{proof}

In other words, $\ker L^r=\ker L=\C\mathbf1$, and $\ran L\cap\ker L=\{0\}$. In the terminology of operator theory, the ascent of $L$ is $1$, and the zero eigenvalue admits no nontrivial chains of generalized eigenvectors. The stability of the kernels above can also be obtained from the ergodic properties of power-bounded operators \cite{gz2002}. Indeed, the entries of $P=I-L/(2\|w\|_\infty)$ are nonnegative and each row sums to $1$, so $P$ is a Markov contraction on $\ell^\infty$. If $(I-P)^2h=0$, put $g=(I-P)h$. Then $Pg=g$, hence $P^nh=h-ng$. The left-hand side is uniformly bounded, which forces $g=0$. Induction then gives equality of the kernels of all orders.

Let $c_{00}$ denote the linear space of all finitely supported complex sequences. Define a bilinear pairing on $c_{00}\times\ell^\infty$ by
\[
 [u,h]:=\sum_{n\ge0}u_nh_n.
\]
Since the matrix of $L$ is symmetric tridiagonal and $L(c_{00})\subseteq c_{00}$, a direct interchange of summation gives
\[
 [Lu,h]=[u,Lh].
\]
Hence, for every complex polynomial $p$,
\[
 [p(L)u,h]=[u,p(L)h].
\]

Let $h^k=L^kd$, $k\ge0$.

\begin{lemma}[Half-line difference lemma]\label{sep}
If a finitely supported sequence $u$ satisfies
$[u,h^k]=0$ for all $k\ge0$, then $u=0$.
In particular, the sequences
\[
 \gamma_i=\bigl(h^k_{i+1}-h^k_i\bigr)_{k\ge0},\qquad i\ge0,
\]
are pairwise distinct.
\end{lemma}

\begin{proof}
Suppose, towards a contradiction, that $p(L)d=0$ for some nonzero polynomial $p$. Write $p(z)=z^rq(z)$ with $q(0)\ne0$. If $r\ge1$, then $q(L)d$ is constant by Lemma~\ref{kerL}. For $r=0$ we have $q(L)d=0$ directly. Write $q(z)=q(0)+zs(z)$ and set $h=s(L)d$. Since $L$ is bounded on $\ell^\infty$, so is the sequence $h$, and $q(L)d=q(0)d+Lh$. By $(\ast)$, the partial sums of this constant sequence are
\[
 w_n\bigl(q(0)+h_n-h_{n+1}\bigr).
\]
The partial sums are bounded, so this constant must be zero. Dividing by $w_n>0$ yields $h_{n+1}-h_n=q(0)$ for every $n$, contradicting the boundedness of $h$. Thus no nonzero polynomial annihilates $d$ under $L$.

Let $\delta_n$ be the $n$th coordinate vector.
The support of $L^k\delta_0$ is contained in $\{0,\ldots,k\}$, and its $k$th coordinate is
$(-1)^kw_0\cdots w_{k-1}$, which is nonzero. For each $m$, triangularity shows that $\delta_0,L\delta_0,\ldots,L^m\delta_0$ form a basis for the sequences supported in $\{0,\ldots,m\}$. Hence the vectors $L^k\delta_0$ span $c_{00}$.
Accordingly, we can write $u=p(L)\delta_0$. For every $k\ge0$, the bilinear pairing gives
\[
 \begin{split}
 0=[u,h^k]&=[u,L^kd]\\
 &=[p(L)\delta_0,L^kd]\\
 &=[\delta_0,p(L)L^kd]\\
 &=[\delta_0,L^kp(L)d]\\
 &=[L^k\delta_0,p(L)d].
 \end{split}
\]
Since the vectors $L^k\delta_0$ span all finitely supported sequences, we obtain $p(L)d=0$, so $p=0$ and $u=0$.
If $\gamma_i=\gamma_j$ with $i\ne j$, then the nonzero finitely supported sequence
$\delta_{i+1}-\delta_i-\delta_{j+1}+\delta_j$ violates the conclusion just proved.
\end{proof}

\section{Separating the shift terms and matching the weights}\label{sec:match}
We return to the setting of Theorem~\ref{main}. Write $S_i=E_{i+1,i}$. For $T=T_+$ put $\varepsilon=1$ and $R_j=S_j$. For $T=T_-$ put $\varepsilon=-1$ and $R_j=S_j^*$. Let $\mathcal N=W^*(T)$. Then
\[
 T=\sum_{i\ge0}a_iS_i\otimes I+\sum_{j\ge0}b_jI\otimes R_j
\]
(converging in the strong operator topology).
For clarity, the objects $L,d,h^k$ constructed from $w_n=a_n^2$ are denoted by $L_a,d^a,h^{a,k}$, and those constructed from $w_n=b_n^2$ by $L_b,d^b,h^{b,k}$. Set
\[
 D_k=\operatorname{diag}(h^{a,k})\otimes I+\varepsilon I\otimes\operatorname{diag}(h^{b,k}).
\]
First, $D_0=[T^*,T]\in W^*(T)$. By the two equivalent expressions for the double commutator, $D_{k+1}=[T^*,[T,D_k]]$, so all $D_k$ are self-adjoint operators in $W^*(T)$.

We call the pair of indices $i,i+1$ the $i$th edge, irrespective of the direction of the shift. To the edges in the first and second tensor factors we assign the sequences
\[
 \gamma^a_i=\bigl(h^{a,k}_{i+1}-h^{a,k}_i\bigr)_{k\ge0},
 \qquad
 \gamma^b_j=\bigl(h^{b,k}_{j+1}-h^{b,k}_j\bigr)_{k\ge0},
\]
respectively. By Lemma~\ref{sep}, the sequences are pairwise distinct within each factor.

\begin{lemma}\label{filter}
For every $\gamma=(\gamma_k)_{k\ge0}$ in $\{\gamma_i^a:i\ge0\}\cup\{\gamma_j^b:j\ge0\}$, we have
\begin{equation}\label{edges}
 X_\gamma=\sum_{\gamma_i^a=\gamma}a_iS_i\otimes I+
 \sum_{\gamma_j^b=\gamma}b_jI\otimes R_j\in\mathcal N.
\end{equation}
Each of the two sums contains at most one term.
\end{lemma}
\begin{proof}
A direct computation gives
\[
 [D_k,S_i\otimes I]=\gamma^a_{i,k}S_i\otimes I,\qquad
 [D_k,I\otimes R_j]=\gamma^b_{j,k}I\otimes R_j,
\]
where $\gamma^a_{i,k}$ denotes the $k$th entry of $\gamma_i^a$, and similarly for the notation on the right. In particular, when $\varepsilon=-1$,
\[
 [-\operatorname{diag}(h^{b,k}),S_j^*]=(h^{b,k}_{j+1}-h^{b,k}_j)S_j^*.
\]
Thus the computations in the two directions give the same differences.

To isolate the edges with a prescribed sequence $\gamma$, consider operators of the form
\[
 X=X_a\otimes I+I\otimes X_b\in\mathcal N,\qquad
 X_a=\sum_ix_iS_i,\quad X_b=\sum_jy_jR_j,
\]
where $(x_i)$ and $(y_j)$ are bounded complex sequences, possibly with zero terms, and both series converge in the strong operator topology. In the same-direction case, $X_ae_i=x_ie_{i+1}$ and $X_be_j=y_je_{j+1}$. In the opposite-direction case, the second formula is replaced by $X_be_{j+1}=y_je_j$ and $X_be_0=0$.
Fix $k\ge0$. For $R>0$ define
\[
 \Phi_{k,R}(X)=\frac1{2R}\int_{-R}^{R}e^{-it\gamma_k}e^{itD_k}Xe^{-itD_k}\,dt .
\]
The integrand is norm-continuous and takes values in $\mathcal N$, so the norm integral belongs to $\mathcal N$. Unitary conjugation gives $\|\Phi_{k,R}(X)\|\le\|X\|$. The coefficient $x_i$ is multiplied by
\[
 \frac{1}{2R}\int_{-R}^R
 e^{it(h^{a,k}_{i+1}-h^{a,k}_i-\gamma_k)}\,dt ,
\]
and $y_j$ is multiplied by the analogous expression with $\gamma^b_{j,k}$ in place of $\gamma^a_{i,k}$. Each multiplier has modulus at most $1$. It is identically $1$ if the corresponding entry equals $\gamma_k$ and tends to $0$ otherwise. The averages therefore converge on the linear span of the tensor basis. The uniform norm bound implies strong convergence on $H\otimes H$. The limit $\Phi_k(X)$ belongs to $\mathcal N$ and retains precisely the terms matching $\gamma$ in coordinate $k$.

Starting with $X=T$, form $X^{(m)}=\Phi_m\cdots\Phi_0(T)$. Each surviving coefficient equals its original weight, and the corresponding sequence agrees with $\gamma$ through index $m$. As $m\to\infty$, these operators converge on every basis vector to $X_\gamma$. Since $\|X^{(m)}\|\le\|T\|$, the convergence is strong, so $X_\gamma\in\mathcal N$. The final assertion follows from Lemma~\ref{sep}.
\end{proof}

\begin{lemma}\label{match}
If $T$ is reducible, then $a=b$, and $S_i\otimes I+I\otimes R_i\in\mathcal N$ for every $i\ge0$.
\end{lemma}
\begin{proof}
If exactly one of the sums in \eqref{edges} is nonempty, then $\mathcal N$ contains a matrix unit on one side, contradicting Lemma~\ref{unit}. Therefore the edges on the two sides match one-to-one. Let the corresponding bijection be $\pi\colon\N_0\to\N_0$. Then
\[
 X_i=a_iS_i\otimes I+b_{\pi(i)}I\otimes R_{\pi(i)}\in\mathcal N.
\]
First we prove that matched weights are equal. Regardless of the direction, we have
\[
 [[S_i,S_i^*],S_i]=2S_i,\qquad
 [[S_i^*,S_i],S_i^*]=2S_i^*.
\]
Since operators on different tensor factors commute, we obtain
\[
 [[X_i,X_i^*],X_i]
 =
 2a_i^3S_i\otimes I+
 2b_{\pi(i)}^3I\otimes R_{\pi(i)}.
\]
If $a_i\ne b_{\pi(i)}$, then
\[
 [[X_i,X_i^*],X_i]-2b_{\pi(i)}^2X_i
 =2a_i(a_i^2-b_{\pi(i)}^2)S_i\otimes I
\]
is a nonzero multiple of $S_i\otimes I$, contradicting Lemma~\ref{unit}. Hence $a_i=b_{\pi(i)}$.

Next we prove that the matching preserves adjacency. From $[S_i^*,S_j^*]=-[S_i,S_j]^*$ it follows that
\[
 [S_i,S_j]\ne0
 \iff [R_i,R_j]\ne0\iff |i-j|=1.
\]
On the other hand,
\[
 \begin{aligned}
 {}[X_i,X_j]
 ={}&a_ia_j[S_i,S_j]\otimes I\\
 &+b_{\pi(i)}b_{\pi(j)}
 I\otimes[R_{\pi(i)},R_{\pi(j)}].
 \end{aligned}
\]
If exactly one of
\[
 |i-j|=1
 \quad\text{and}\quad
 |\pi(i)-\pi(j)|=1
\]
holds, then the commutator is a nonzero multiple of a matrix unit in just one tensor factor, again contradicting Lemma~\ref{unit}. Hence
\[
 |i-j|=1\iff|\pi(i)-\pi(j)|=1.
\]
Therefore $\pi$ is an automorphism of the half-line path graph (see \cite[Section~3]{bp2015}). In the half-line path graph, only vertex $0$ has degree $1$, so $\pi(0)=0$. Since graph distances are preserved, $\pi(i)=i$. Thus $a_i=b_i$, and dividing $X_i$ by $a_i$ gives the conclusion.
\end{proof}

\section{The joint commutant when the weight sequences agree}\label{sec:equal}
\begin{proof}[Proof of Theorem~\ref{main}]
Write $e_{ij}=e_i\otimes e_j$ throughout the proof.
By Lemma~\ref{match}, it suffices to consider $a=b$. In this case, the difference data on the two sides corresponding to $D_k$ agree at the same positions, so regardless of whether $T$ is reducible, Lemma~\ref{filter} gives
\[
 S_i\otimes I+I\otimes R_i\in W^*(T)\qquad(i\ge0).
\]

\smallskip\noindent\textbf{Same-direction case.}
Take $T=T_+$. Then the operators given by Lemma~\ref{filter} are
\[
 X_\gamma=\sum_{\gamma_i^a=\gamma}a_iS_i\otimes I+
 \sum_{\gamma_j^b=\gamma}b_jI\otimes S_j.
\]
Since $a=b$, $F$ commutes with both $T$ and $T^*$.
Set $\Delta(Y):=Y\otimes I+I\otimes Y$.
By the above, each $\Delta(E_{i+1,i})$ lies in $W^*(T)$.
Taking adjoints gives $\Delta(E_{i,i+1})$. Since $[\Delta(X),\Delta(Y)]=\Delta([X,Y])$ and $[E_{ij},E_{jk}]=E_{ik}$ for $i\ne k$, induction on $|i-j|$ gives $\Delta(E_{ij})$ for all $i\ne j$. Now $[E_{ij},E_{ji}]=P_i-P_j$ gives $\Delta(P_i-P_j)$. For fixed $i$, letting $j\to\infty$ yields $\Delta(P_i)\in W^*(T)$ because $P_j\to0$ strongly.

Since
\[
 \Delta(P_0)\Delta(P_1)
 =P_0\otimes P_1+P_1\otimes P_0,
\]
every $Q\in W^*(T)'$ leaves the range $\operatorname{span}\{e_{01},e_{10}\}$ of this projection invariant. Thus, for some $u,v\in\C$,
\[
 Qe_{01}=ue_{01}+ve_{10}.
\]
Let
\[
 R=Q-uI-vF.
\]
Then $R\in W^*(T)'$ and $Re_{01}=0$. It now suffices to prove that $e_{01}$ is a cyclic vector for $W^*(T)$. In fact, for every $j\geq1$,
\[
 \Delta(E_{j1})e_{01}=e_{0j}.
\]
Hence, for every $i\geq0$ and $j\geq1$,
\[
 \Delta(E_{i0})e_{0j}=e_{ij}.
\]
Finally, for every $i\geq0$, choose $j\geq1$ with $j\ne i$. Then
\[
 \Delta(E_{0j})e_{ij}=e_{i0}.
\]
Therefore
\[
 \overline{W^*(T)e_{01}}=H\otimes H.
\]
Since $R\in W^*(T)'$ and $Re_{01}=0$, we obtain $R=0$. Hence
\[
 \{T,T^*\}'=\operatorname{span}_{\mathbb C}\{I,F\}.
\]
Its two nontrivial projections are $(I+F)/2$ and $(I-F)/2$, whose ranges are the two subspaces in the theorem. Since these projections are orthogonal and sum to $I$, neither dominates a smaller nonzero reducing projection.

\smallskip\noindent\textbf{Opposite-direction case.}
Take $T=T_-$. Then
\[
 D_k=\diag(h^{a,k})\otimes I-I\otimes\diag(h^{b,k}),\qquad
 X_\gamma=\sum_{\gamma_i^a=\gamma}a_iS_i\otimes I+
 \sum_{\gamma_j^b=\gamma}b_jI\otimes S_j^*.
\]
As in Lemma~\ref{filter}, the sign in $D_k$ cancels the sign from reversing the second shift. If a matrix unit is isolated in the second tensor factor, one can apply Lemma~\ref{unit} to $FT_-^*F=B\otimes I+I\otimes A^*$. When $a=b$, the paired terms now involve $S_i^*$ in the second factor. This allows us to construct a rank-one projection.

By Lemma~\ref{filter},
\[
 U_i=S_i\otimes I+I\otimes S_i^*
 \in W^*(T).
\]
Since
\[
 S_i^2=(S_i^*)^2=0,
\]
a direct computation gives
\[
 U_i^2=2S_i\otimes S_i^*.
\]
In particular,
\[
 U_0^2=2E_{10}\otimes E_{01}.
\]
Hence
\[
 \begin{aligned}
 \frac14(U_0^2)^*U_0^2&=E_{01}E_{10}\otimes E_{10}E_{01}\\
 &=P_0\otimes P_1.
 \end{aligned}
\]
Therefore
\[
 P_0\otimes P_1\in W^*(T).
\]
This projection has range $\C e_{01}$. 

Thus, for any $Q\in W^*(T)'$,
\[
 Qe_{01}=\lambda e_{01}.
\]
It remains only to prove that $e_{01}$ is a cyclic vector for $W^*(T)$.

Set
\[
 \mathcal M:=\overline{W^*(T)e_{01}}.
\]
Since $U_0^2e_{01}=2e_{10}$, we have $e_{10}\in\mathcal M$. For $j\geq1$, $U_j^*e_{0j}=e_{0,j+1}$.
Therefore
\[
 e_{0j}\in\mathcal M,\qquad j\geq1.
\]
Using $U_ie_{ij}=e_{i+1,j}$ for $i+1<j$, induction gives
\[
 e_{ij}\in\mathcal M,\qquad i<j.
\]
Similarly, starting from $e_{10}$, using $U_ie_{i0}=e_{i+1,0}$ for $i\geq1$ and $U_j^*e_{ij}=e_{i,j+1}$ for $j+1<i$, we obtain
\[
 e_{ij}\in\mathcal M,\qquad i>j.
\]
Hence
\[
 e_{ij}\in\mathcal M,\qquad i\ne j.
\]

Note that $U_ie_{i,i+1}=e_{ii}+e_{i+1,i+1}$, so
\[
 e_{ii}+e_{i+1,i+1}\in\mathcal M.
\]
These vectors span a dense subspace of the diagonal subspace. Indeed, if
\[
 x=\sum_{i\geq0}c_ie_{ii}
\]
is orthogonal to all these vectors, then $c_i+c_{i+1}=0$, so $c_i=(-1)^ic_0$. Since $(c_i)\in\ell^2$, we must have $c_0=0$. Therefore
\[
 \mathcal M=H\otimes H.
\]

Since $(Q-\lambda I)e_{01}=0$ and $Q-\lambda I\in W^*(T)'$, we have $(Q-\lambda I)Xe_{01}=0$ for every $X\in W^*(T)$. By the cyclicity of $e_{01}$, $Q=\lambda I$. Thus $\{T,T^*\}'=\mathbb CI$, so $T$ is irreducible.

\end{proof}

The last density argument depends on the infinite length of the half-line. Indeed, let $J$ be a truncated unilateral weighted shift with positive weights in dimension $d\ge2$. Then $\sum_{i=0}^{d-1}(-1)^ie_{ii}$ is annihilated by both $J\otimes I+I\otimes J^*$ and its adjoint, so this finite-dimensional tensor sum is reducible. In the infinite-dimensional case, the same alternating sequence does not belong to $\ell^2$.

\section{Two applications to weighted Hardy spaces}\label{sec:app}
Let $\omega=(\omega_n)$ and $\delta=(\delta_n)$ be sequences of positive numbers such that
\[
 a_n=\omega_{n+1}/\omega_n,\qquad b_n=\delta_{n+1}/\delta_n
\]
are both bounded. Let $H^2(\omega,\delta)$ be the completion of the space of bivariate polynomials with respect to the norm
\[
 \left\|\sum_{i,j\ge0}c_{ij}z^iw^j\right\|^2
 =\sum_{i,j\ge0}|c_{ij}|^2\omega_i^2\delta_j^2.
\]
Elements of this completion are formal power series that need not converge on the entire bidisk. Given $a$ and $b$, the corresponding space is obtained by setting $\omega_0=\delta_0=1$ and using the above recurrence. Following the convention of \cite{gw2018}, $\omega\sim\delta$ means $a=b$, that is, the two sequences of monomial norms are proportional. Let $[f]_T$ denote the smallest reducing subspace containing $f$.

\begin{corollary}\label{hardy}
On $H^2(\omega,\delta)$, $M_{z+w}$ is reducible if and only if $\omega\sim\delta$. In that case it has exactly two nontrivial reducing subspaces, and
\[
 H^2(\omega,\delta)=[1]_{M_{z+w}}\oplus[z-w]_{M_{z+w}}.
\]
For any such $\omega$ and $\delta$, the operator $T_{z+\bar w}:=M_z+M_w^*$ is irreducible.
\end{corollary}
\begin{proof}
The unitary map $e_i\otimes e_j\mapsto z^iw^j/(\omega_i\delta_j)$ transforms $T_+$ and $T_-$ into $M_{z+w}$ and $T_{z+\bar w}$, respectively. By Theorem~\ref{main}, it remains only to identify the reducing subspaces when $\omega\sim\delta$. In this case $\omega_i\delta_j=\omega_j\delta_i$, so $F$ corresponds to interchange of the variables. Since $1$ and $z-w$ are nonzero symmetric and antisymmetric functions, respectively, and both subspaces are minimal, the stated decomposition holds.
\end{proof}
The first part of Corollary~\ref{hardy} proves the conjecture of Guo and Wang \cite[Conjecture~4.8]{gw2018}, and the second part establishes the irreducibility of the type~II standard model discussed after \cite[Proposition~5.5]{wgm2026}.

\section{Bilateral weighted shifts}

We record two further results for bounded weighted shifts with strictly positive weights. If $A$ is a forward unilateral weighted shift and $B$ is an irreducible bilateral weighted shift, then both $A\otimes I+I\otimes B$ and $A^*\otimes I+I\otimes B$ are irreducible. If $A$ and $B$ are irreducible bilateral weighted shifts with weight sequences $(a_n)_{n\in\mathbb Z}$ and $(b_n)_{n\in\mathbb Z}$, respectively, then $A\otimes I+I\otimes B$ is irreducible if and only if there is no $k\in\mathbb Z$ such that $a_n=b_{n+k}$ for every $n\in\mathbb Z$. The proofs are more involved than those for unilateral shifts and will be presented in a subsequent paper.

\section*{Declaration of generative AI and AI-assisted technologies in the writing process}
In the course of investigating a conjecture from his earlier joint work, the author provided OpenAI's ChatGPT-6.3 Astra with his published papers. ChatGPT found a complete proof. The author independently reorganized and simplified the argument and verified the proof in full. ChatGPT also assisted with the presentation and English editing of the manuscript. The author takes full responsibility for its contents. I am delighted that this decade-old problem has come back to me and that I have been able to resolve it completely.

\section*{Acknowledgements}
This work was supported by the National Natural Science Foundation of China (Grant No.~11601418).

\end{document}